\documentclass[11pt]{article}%
\usepackage{amssymb,amsfonts,amsmath,amssymb}
\usepackage{mdwlist}
\newtheorem{theorem}{Theorem}[section]%
\newtheorem{lemma}[theorem]{Lemma}%
\newtheorem{defi}[theorem]{Definition}%
\newtheorem{rem}[theorem]{Remark}%
 \def\O{\Omega}

\def\lg{\langle} \def\rg{\rangle}

\def\di{\bigm|}

\def\f{\noindent}
\def\rr#1{\item[{\rm (#1)}]}

\def\qed{\hfill $\Box$}

\def\demo{{\bf Proof}\hskip10pt}

\def\char{\hbox{\ \rm char\ }}

\def\mod{\hbox{\rm mod }}

\makeatletter
\@addtoreset{equation}{section}
\makeatother

\usepackage[latin1]{inputenc}

\begin{document}
\baselineskip=16pt
\title{  Finite $p$-groups all of whose non-abelian subgroups are self-centralizing
\thanks{This work was supported by NSFC (Nos.12371022,12271318).}}
\author{Jingjing Duan, Lijian An and Qiang wei Song \thanks{Corresponding author. e-mail:sspsqw@163.com}\\
\footnotesize\em Shanxi Key Laboratory of Cryptography and Data Security,\\
\footnotesize\em School of Mathematical Sciences, Shanxi Normal University, \\
\footnotesize\em Taiyuan,  Shanxi 030031, P.R. China}
\date{}
\maketitle

\begin{abstract}

A subgroup $H$ of finite group $G$ is said to be self-centralizing if $C_G(H)\leq H$.
In this paper, we concentrate on finite $p$-groups (with $p\ge 5$) all of whose non-abelian subgroups are self-centralizing. Such groups are classified up to isomorphism.

\medskip
\vspace{0.2cm}

 \f {\bf Key Words:} self-centralizing subgroups;
minimal non-abelian subgroups; metabelian.

\medskip
\f {\it \bf AMS Subject Classifications:} 20D15.
\end{abstract}

\section{Introduction}

A subgroup $H$ of finite group $G$ is said to be self-centralizing if $C_G(H)\leq H$. Following C. Delizia et al. \cite{DDMN}, the class of groups in which every non-abelian subgroup is self-centralizing is denoted by $\mathfrak{U}$.
In \cite{DDMN}, C. Delizia et al. showed that all finite metacyclic $p$-groups belong to $\mathfrak{U}$ and classified the finite $p$-groups in $\mathfrak{U}$ that have maximal class or exponent $p$. In \cite{AQZ}, we classified the finite $p$-groups in $\mathfrak{U}$ for $p=2$. In this paper, we classify finite $p$-groups in $\mathfrak{U}$ for $p\ge 5$. Actually, we get the following result.

\begin{theorem}\label{th}
Let $G$ be a finite $p$-group with $p\ge 5$. Then $G\in\mathfrak{U}$ if and only if $G$ is one of the following groups:
\begin{itemize*}

\item[{\rm(A1)}] abelian $p$-groups.

\item[{\rm(A2)}] non-abelian metacyclic $p$-groups.

\item[{\rm(A3)}] $\lg a,b,c\mid a^{p^m}=b^{p^n}=c^p=1, [a,b]=c,[c,a]=[c,b]=1\rg$.

\item[{\rm(A4)}] $p$-groups of maximal class with an abelian maximal subgroup.

\item[{\rm (A5)}] groups listed in {\rm \cite[Theorem 3.13, 5.3 and 5.5]{XAZ}}.

\item[{\rm (B1)}] $\lg a,b,d\mid a^{p^n}=b^{p^2}=d^{p^2}=1,[a,b]=d^{p},[d,a]=b^{\alpha p}d^{\beta p},[d,b]=1\rg$, where $\beta^2-4\alpha$ is a quadratic non-residue modulo $p$. There are two mutually non-isomorphic types for this group. If $\beta=0$, then it is isomorphic to the group of Type {\rm (B1-1)}; if $\beta\ne 0$, then it is isomorphic to a group of Type {\rm (B1-2)} for some $u$.

\begin{itemize*}
\item[{\rm (B1-1)}] $\lg a,b,d\mid a^{p^n}=b^{p^2}=d^{p^2}=1,[a,b]=d^p,[d,a]=b^{-\nu p},[d,b]=1\rg$, where $\nu$ is a fixed quadratic non-residue modulo $p$;

\item[{\rm (B1-2)}] $\lg a,b,d\mid a^{p^n}=b^{p^2}=d^{p^2}=1,[a,b]=d^p,[d,a]=b^{up}d^p,[d,b]=1\rg$, $u$ such that $4u=1-\rho^{(2r+1)}$, $1\leq r\leq \frac{1}{2}(p-1)$ where $\rho$ is the minimal prime root modulo $p$.

\end{itemize*}
\item[{\rm (B2)}] $\lg a,b,d\mid a^{p^n}=b^{p^2}=d^p=1,[a,b]=a^{p^{n-1}},[d,a]=b^p,[d,b]=1\rg$, where $n\ge 2$.

\item[{\rm(C1)}] $\lg a,c,d\mid a^{p^2}=c^{p^3}=d^{p^2}=1,[a,c]=d,[d,a]=c^{\alpha p^2}d^{\beta p},[d,c]=a^{\gamma p}d^{\delta p}\rg$, where $p\nmid \gamma$, $\beta^2-4\alpha$ is a quadratic non-residue modulo $p$.

\item[{\rm(C2)}] $\lg a,b,c\mid a^{p^3}=b^{p^3}=c^{p^2}=1, [a,b]=c, [c,b]=a^{\alpha\gamma p+ip^2}b^{jp^2}c^{\alpha\gamma p}, [a,c]=a^{-\frac{p+1}{2}\alpha\gamma p^2}b^{\gamma p+kp^2}
    \\c^{-\gamma p},[a,b^p]=a^{-\frac{p+1}{2}\alpha\gamma p^2}c^p,
[a^p,b]=b^{-\frac{p-1}{2}\gamma p^2}c^p\rg$, where $\gamma=1$
or $-\alpha$, $-\alpha$ is a fixed non-residue modulo $p$.

\item[{\rm (D1)}] $\lg a_{1}, a_{2}, \cdots, a_p,b\mid a_{1}^{p^2}= a_{i}^{p^{q+1}}=
a_{j}^{p^q}=b^{p^n}=1, a_{1}^{p}=a_{r+1}^{p^{q}},
[a_{1},b]=b^{p^{n-1}}, [a_{k}, b]=a_{k+1}, [a_{p},
b]=\prod\limits_{t=2}^{p}a_{t}^{-\left(p\atop {t-1}\right)}, [a_{u},
a_{v}]=1\rg$, where $2\leq c=(p-1)q+r$, $1\leq
r\leq p-1$, $2\leq i\leq r+1$, $r+2\leq j\leq p$, $2\leq k\leq p-1$,
$1\leq u, v\leq p$, $n\geq2$ and $|G|=p^{n+c+1}$.


\item[{\rm(D2)}] $\lg a,c,d\mid a^{p^2}=c^{p^2}=d^{p^2}=1,[a,c]=d,[d,c]=c^{p}d^{up},[a,d]=a^{p}d^{tp}\rg$.

\item[{\rm(E1)}] $\lg a,b,c,d\mid
a^p=b^{p^2}=c^{p^2}=d^{p^2}=1,
[b,c]=d, [a,b]=c^{-p}, [a,c]=b^{kp}, [d,b]=b^{p}c^{-vp}, [d,c]=c^{-p}b^{tp}\rg$, where $-k$ and $(t-kv)^2+4k$ are  quadratic non-residues modulo $p$.

\end{itemize*}
\end{theorem}

\begin{rem}
The group of Type {\rm (D1)} with $n=c=2$ is coincide with the group of Type {\rm (B2)} with $n=2$.
\end{rem}

Let $G$ be a finite $p$-group. We use  $d(G)$ and $p^{e(G)}$
to denote  the minimal number of generators
and the exponent of $G$, respectively. For any integer $s$ with
$0\le s\le e=e(G)$, we define
$$\Omega_s(G)=\lg a\in G\di a^{p^s}=1\rg\  \mbox{and}\ \mho_s(G)=\lg a^{p^s}\di a\in G\rg.$$
In this paper we use $C_{p^m}$ to denote the cyclic group of order $p^m$. For other notation and terminology the reader is referred to \cite{Hup}.

\section {The outline of the proof to Theorem \ref{th}}

First of all, we introduce another class of $p$-groups. Following  \cite{XAZ}, a finite $p$-group $G$ is called a $\mathcal{B}_{p}$-group if all non-abelian proper subgroups of $G$ are generated by two elements. If $G$ is a non-abelian $\mathcal{B}_{p}$-group, then either $d(G)=2$ or $d(G)=3$. For convenience, $G$ is called a $\mathcal{B}_{p}(2)$-group if $d(G)=2$, and a $\mathcal{B}_{p}(3)$-group if $d(G)=3$. $\mathcal{B}_{p}$-groups were classified in \cite{XAZ} and \cite{ZSAX}.

If $G$ is a $\mathcal{B}_{p}(2)$-group, then it is also a $\mathfrak{U}$-group. In fact, let $G$ be a $\mathcal{B}_{p}(2)$-group and $H$ a non-abelian subgroup of $G$. If $C_G(H)\not\le H$, then taking $c\in C_G(H)\setminus H$, the minimal number of generators of $H\lg c\rg$ is 3, which contradicts that $G$ is a $\mathcal{B}_{p}(2)$-group. Hence $G$ is a $\mathfrak{U}$-group.

If $G$ is a $\mathcal{B}_{p}(2)$-group, then, by \cite[Main Theorem]{XAZ}, $G$ is one of the groups of Types (A2)--(A5).

A $\mathcal{B}_{p}(3)$-group is not always in $\mathfrak{U}$. We can pick out $\mathcal{B}_{p}(3)$-groups which is in $\mathfrak{U}$. Following from \cite[Main Theorem]{XAZ}, such groups are in $\mathcal{A}_2$ (every maximal subgroup is either abelian or minimal non-abelian). By \cite{ZSAX}, they are groups of Types {\rm (B1) and (B2)}.

If $G$ is not a $\mathcal{B}_{p}(2)$-group, then $G$ must contain a minimal non-$\mathcal{B}_{p}(2)$-group $M$. That is, $M$ is not a $\mathcal{B}_{p}(2)$-group, while every non-abelian proper subgroup of $M$ is a $\mathcal{B}_{p}(2)$-group. It is easy to see that $M$ is a $\mathcal{B}_{p}(3)$-group.

Suppose that $G\in \mathfrak{U}$, $G$ is not a $\mathcal{B}_{p}$-group and $M$ is a minimal non-$\mathcal{B}_{p}(2)$-group of $G$. Then
$M\in \mathfrak{U}$ and $M$ is a proper subgroup of $G$. Hence $M$ is one of the groups of Type {\rm (B1)--(B2)}.
We will find some ``new" $\mathfrak{U}$-groups among extensions of $M$ by $C_p$.  If a ``new" $\mathfrak{U}$-group is a proper subgroup of another $\mathfrak{U}$-group, then we will find some ``newer" $\mathfrak{U}$-groups among extensions of this ``new" $\mathfrak{U}$-group by $C_p$.
Repeat above procedure till we observe the structure of $\mathfrak{U}$-groups. Then we can give a classification of $\mathfrak{U}$-groups by induction.

\section{Preliminaries}

The following results are used in this paper and are gathered here for convenience.

\begin{lemma}{\rm (\cite[Lemma 2.2]{XAZ})}
\label{a1} Suppose that $G$ is
a finite nonabelian $p$-group. Then the following conditions are
equivalent:

{\rm (1)} $G$ is minimal nonabelian;

{\rm (2)} $d(G)=2$ and $|G'|=p$;

{\rm (3)} $d(G)=2$ and $\Phi(G)=Z(G)$.
\end{lemma}

\begin{lemma}{\rm (\cite[Lemma 4.3]{Ber1})}
\label{Ber1} Let $E$ be a subgroup of a $p$-group $G$ such that $|E'|=p$ and $Z(E)=\Phi(E)$. If $[G,E]=E'$, then $G=E*C_G(E)$.
\end{lemma}

\begin{lemma}{\rm (\cite{Tua1}, see also \cite[Aufgabe 2, p.259]{Hup})} \label{Ber} Suppose that a finite non-abelian $p$-group
$G$ has an abelian normal subgroup $A$, and $G/A=\lg bA\rg$ is
cyclic. Then the map $a\mapsto [a,b]$, $a\in A$, is an epimorphism
from $A$ to $G'$, and $G'\cong A/A\cap Z(G)$. In particular, if a
non-abelian $p$-group $G$ has an abelian maximal subgroup, then
$|G|=p|G'||Z(G)|$.
\end{lemma}

\begin{lemma}{\rm (\cite[Lemma 2.10]{Z}\label{a3}} Let $p$ be an odd prime. If $\beta^2-4\alpha\not\equiv 0\ (\mod p)$, then the equation $x^2+\beta xy+\alpha y^2+wx+vy+u=0$ about $x,y$ over $F_p$ has a solution.
\end{lemma}

\begin{defi}A finite $p$-group $G$ is said to be regular if for all $x,y\in G$ there exists $z\in\lg x,y\rg'$ such that $x^py^{p}=(xy)^{p}z^{p}.$
\end{defi}

\begin{lemma}\label{regular}{\rm \cite[Lemma 1.2.11, 1.2.12 \& 1.2.13]{LM}}

\begin{itemize*}
  \rr1 If $c(G)<p$ then $G$ is regular.
  \rr2 If $|G|\le p^p$ then $G$ is regular.
  \rr3 If $|G:\mho_1(G)|<p^p$ then $G$ is regular.
  \rr4 If $x$ and $y$ are elements of a regular $p$-group then $x^{p^i}=y^{p^i}$ if and only if $(xy^{-1})^{p^i}=1$.
  \rr5 If $G$ is regular, then $\Omega_s(G)=\Omega_{\{s\}}(G)$ for all $i\ge 0$.
\end{itemize*}
\end{lemma}

\begin{lemma}\label{regular1}{\rm \cite[Theorem 7.2 (e)]{Ber1}}
Suppose that $G$ is a regular $p$-group and $x,y\in G$. Then $[x^{p^k},y^{p^n}]=1$ if and only if $[x,y]^{p^{k+n}}=1$.
\end{lemma}

We have the following necessary and sufficient condition for $\mathfrak{U}$-groups.
\begin{theorem}\label{p4'}{\rm \cite[Theorem 3.2 ]{AQZ}}
 $G$ is a {\it $\mathfrak{U}$-group} if and only if $G$ satisfies the following property:
\begin{center}
  $H$ is minimal non-abelian for any subgroups $H$ of $G$ such that $|H'|=p$.
\end{center}
\end{theorem}

%

Hall-Witt formula for metabelian groups will be used in this paper. That is,
\begin{lemma}\label{Hall-Witt}
Let $G$ be a $p$-group. Then
$$
[x,y,z^x][y,z,x^y][z,x,y^z]=1.
$$
for any $x,y,z\in G.$ Suppose that $G$ is metabelian (that is, $G^{''}=1$). Then
 $$[x,y,z][y,z,x][z,x,y]=1$$
for any $x,y,z\in G.$
\end{lemma}

\begin{lemma}\label{xu}{\rm (\cite[Lemma 2 \&3]{Xu})} \  Let $G$ be a metabelian group and
$a,b\in G$. For any positive integers $i, j$ and $s$, where $s\geq
2$, let
$$[ia,jb]=[a,b,\underbrace{a,\dots ,a}_{i-1},
\underbrace{b,\dots ,b}_{j-1}].$$ Then
$$[a^m, b^n]=\prod_{i=1}^m\prod_{j=1}^n[ia, jb]^{{m\choose i}{n\choose j}}\ \ {\rm and}
\ \ \ (ab^{-1})^s=a^s\prod_{i+j\leq s}[ia, jb]^{s\choose i+j}b^{-s}.$$
\end{lemma}

%
%
%
%
%

\section {Extension of the group (B1)}

By the proof of \cite[Theorem 3.6]{ZSAX}, we have the following result.
\begin{lemma}\label{nonmetacyclic}
All non-abelian subgroups of the group {\rm (B1)} are nonmetacyclic.
\end{lemma}

\begin{lemma}\label{B1lemma}
 Suppose that $$M=\lg a,b,d\mid a^{p^n}=b^{p^2}=d^{p^2}=1,[a,b]=d^{p},[d,a]=b^{\alpha p}d^{\beta p},[d,b]=1\rg,$$ where $\beta^2-4\alpha$ is a quadratic non-residue modulo $p$. $G\in\mathfrak{U}$ and $G=\lg M, x\rg$, where $M$ is a proper normal subgroup of $G$. Then
\begin{itemize*}
\rr1 $G$ is metabelian and regular.
\rr2 $M'=\lg b^p,d^p\rg\le Z(G)$.
\rr3 $[b,y]^p=[d,y]^p=[b,y^p]=[d,y^p]=1$ for all $y\in G$.
\rr4 $[a^p,y]\ne 1$ for all $y\in G\setminus M$. In particular, $n\ge 2$.
\rr5 If $y\in G\setminus M$ and $y^p\in M$, then $y^p\in A\setminus\Omega_1(A)$.
\end{itemize*}
\end{lemma}
\demo (1) Since $A:=\lg a^p,b,d\rg$ is the unique abelian maximal subgroup of $M$, it is a characteristic subgroup of $M$. Thus $A\unlhd G$.
Since $M/A$ is a chief factor of $G$, $[M,x]\le A$. Hence $G/A$ is abelian, and therefore $G$ is metabelian. Since $|G:\mho_1(G)|\le |G:\lg\mho_1(M),x^p\rg|\le p^4< p^p$, it follows from Lemma \ref{regular} (3) that $G$ is regular.

\medskip

(2) Since $M'\cap Z(G)\ne 1$, we
 may assume that $1\ne \lg b^{ip}d^{jp}\rg\le Z(G)$. Let $d_1=b^id^j$.
Since $[d_1^p,x]=1$, it follows from Lemma \ref{regular1} that $[d_1,x]^p=1$. Hence $[x,d_1]\in\Omega_1(A)=\lg a^{p^{n-1}},b^p,d^p\rg$. Moreover, $[x,d_1,a]=1$. Since $[a,x]\in A$, $[a,x,d_1]=1$. By Lemma \ref{Hall-Witt}, $[d_1,a,x]=[d_1,a,x][a,x,d_1][x,d_1,a]=1$.
By lemma \ref{nonmetacyclic}, $\lg a,d_1\rg$ is not metacyclic. Hence $M'=\lg [a,d_1],d_1^p\rg\le Z(G)$.

\medskip

(3) It follows from (2) and Lemma \ref{regular1}.

\medskip

(4) Otherwise, $[a^p,y]=1$. Let $H=\lg M,y\rg$. By (2), $\Omega_1(A)\le Z(H)$. By Lemma \ref{regular1}, $[a,y]^p=[a,y^p]=1$. Hence $H'\le \Omega_1(A)\le Z(H)$.
Since $[a,y^p]=[b,y^p]=[d,y^p]=1$, we have $y^p\in C_G(M)=Z(M)=\lg a^p,b^p,d^p\rg$.
Let $y^p=a^{ip}b^{jp}d^{kp}$ and $y_1=ya^{-i}b^{-j}d^{-k}$. By Lemma \ref{regular} (4), $y_1^p=1$. For any integers $s$ and $t$, let $K_{st}=\lg ab^sd^t,y_1,b^p,d^p\rg$. Then $d(K_{st})\ge 3$ and $|K_{st}'|\le p$. By Theorem \ref{p4'}, $K_{st}'=1$. Hence $[ab^sd^t,y_1]=1$ for all $s,t$. Thus $[a,y_1]=[b,y_1]=[d,y_1]=1$,  and $H=M\times \lg y_1\rg$, which contradicts that $M$ is self-centralizing.

\medskip

(5) By (3), $y^p\in C_M(d)=A$. If $y^p\in \Omega_1(A)$, then $[a,y^p]=1$. It follows from Lemma \ref{regular1} that $[a^p,y]=1$, which contradicts (4). Hence $y^p\in A\setminus \Omega_1(A)$.
\qed

\begin{lemma}\label{I1}
Let $G\in\mathfrak{U}$. If $G$ contains a maximal subgroup which is isomorphic to the group ${\rm(B1)}$, then $G$ is
\begin{itemize*}
\item[{\rm(C1)}] $\lg a,c,d\mid a^{p^2}=c^{p^3}=d^{p^2}=1,[a,c]=d,[d,a]=c^{\alpha p^2}d^{\beta p},[d,c]=a^{\gamma p}d^{\delta p}\rg$, where $p\nmid \gamma$, $\beta^2-4\alpha$ is a quadratic non-residue modulo $p$.
\end{itemize*}
\end{lemma}
\demo
Let $M$ be a maximal subgroup which is isomorphic to the group (B1). Then
 $$M=\lg a,b,d\mid a^{p^n}=b^{p^2}=d^{p^2}=1,[a,b]=d^{p},[d,a]=b^{\alpha p}d^{\beta p},[d,b]=1\rg,$$ where $\beta^2-4\alpha$ is a quadratic non-residue modulo $p$.
Take $x\in G\setminus M$. Then $G=\lg x,a,b,d\rg$.
By Lemma \ref{B1lemma}, $G$ is metabelian and regular, $n\ge 2$,
 \begin{equation}\label{4.1}
[b,x]^p=[d,x]^p=1,
\end{equation}
and $x^p\in A\setminus\Omega_1(A)$. Hence we may let $x^p=a^{i_1p}b^{j_1}d^{k_1}$. Since $[a,x^p]\in M'$, by Lemma \ref{regular1},
\begin{equation}\label{4.4}
[a,x]^p\in M'\ \mbox{and}\ [a^p,x]\in M'.
\end{equation}
By \cite[III 1.11]{Hup}, $\lg a,x\rg'=\lg [a,x]^g\mid g\in\lg a,x\rg\rg$. It follows from (\ref{4.4}) and Lemma \ref{regular} (5) that $\exp(\lg a,x\rg'/M')=p$. Hence
\begin{equation}\label{4.5}
\mho_1(\lg a,x\rg')\le M'.
\end{equation}
Since $G$ is regular, there exists $z\in \lg a,x\rg'$ such that $(xa^{-i_1})^p=b^{j_1}d^{k_1}z^p$. By {\rm (\ref{4.5})}, $z^p\in M'=\lg b^p,d^p\rg$. Replacing $x$ with $xa^{-i_1}$, we may assume that $x^p=b^{j_2}d^{k_2}$. By Lemma \ref{B1lemma} (5), we have $p\nmid j_2$ or $p\nmid k_2$.
Since $1\ne [a,b^{j_2}d^{k_2}]=[a,x^p]\in M'$, by Lemma \ref{regular1}, $1\ne [a,x]^p\in M'$. Hence
we may let $[a,x]=a^{i_3p^{n-1}}b^{j_3}d^{k_3}$, where $p\nmid j_3$ or $p\nmid k_3.$
Thus $[a,b^{j_2}d^{k_2}]=b^{j_3p}d^{k_3p}$. By Lemma \ref{nonmetacyclic}, $\lg b^{j_2}d^{k_2}\rg\ne \lg b^{j_3}d^{k_3}\rg$.
Replacing $b$, $d$ with $b^{j_2}d^{k_2}$, $a^{i_3p^{n-1}}b^{j_3}d^{k_3}$ respectively, we have $x^p=b$ and $[a,x]=d$.
Notice that above replacement only change the value of $(\alpha,\beta)$.

\medskip

Let $K=\lg a^p,x,d\rg$. Then, $d(K)=3$ and $d^p\in K'$. By Theorem \ref{p4'}, $|K'|\ne p$. Hence
\begin{equation}\label{4.10}
[d,x]\not\in\lg d^p\rg
\end{equation}
By (\ref{4.1}), we may let
\begin{equation}\label{4.11}
[d,x]=a^{i_4p^{n-1}}b^{j_4p}d^{k_4p}.
\end{equation}
We claim that $n=2$. Otherwise, by (\ref{4.11}), $\lg d,x\rg$ is minimal non-abelian. Hence $n=3$ and $p\nmid i_4$, since $a^{p^2}\in C_G(\lg d,x\rg)\le \lg d,x\rg$. For integers $s$ and $t$, let $K_{st}=\lg da^{sp}, xa^t\rg$. Then $K_{st}$ is minimal non-abelian and $K_{st}'=\lg a^{i_4p^{2}}b^{(j_4+\alpha t)p}d^{(k_4+\beta t+s)p}\rg$. By Lemma \ref{a1}, $Z(K_{s,t})=\Phi(K_{s,t})=\lg d^pa^{sp^2}, ba^{tp}, a^{i_4p^{2}}b^{(j_4+\alpha t)p}d^{(k_4+\beta t+s)p} \rg$.
Since $\lg a^{p^2},b^p,d^p\rg\in C_G(K_{s,t})=Z(K_{s,t})$, $Z(K_{s,t})$ is not cyclic. It follows that
$$\left|
 \begin{array}{ccc}
 s& 0 &1\\
 t& 1& 0\\
 i_4 &j_4+\alpha t&k_4+\beta t+s
 \end{array}
 \right|=s^2+\beta st+\alpha t^2+k_4s+j_4t-i_4\ne 0,$$
for all $s$ and $t$. This contradicts Lemma \ref{a3}, since $\beta^2-4\alpha$ is a quadratic non-residue modulo $p$.
Hence $n=2$. By calculation, $[d,a^{-\alpha^{-1}j_4}x]=a^{i_4p}d^{k_4p-\alpha^{-1}\beta j_4p}$ and $(a^{-\alpha^{-1}j_4}x)^{p^2}=x^{p^2}=b^p$.
Replacing $x$ and $k_4$ with $a^{-\alpha^{-1}j_4}x$ and $k_4-\alpha^{-1}\beta j_4$ respectively, we have $[a,x]=d, [d,a]=x^{\alpha p^2}d^{\beta p}, [d,x]=a^{i_4p}d^{k_4p}$.
By (\ref{4.10}), $p\nmid i_4$. In this case, $G$ is a group of Type (C1).
\qed

\begin{lemma}\label{C1lemma}
 Suppose that $$N=\lg a,c,d\mid a^{p^2}=c^{p^3}=d^{p^2}=1,[a,c]=d,[d,a]=c^{\alpha p^2}d^{\beta p},[d,c]=a^{\gamma p}d^{\delta p}\rg,$$ where $p\nmid \gamma$, $\beta^2-4\alpha$ is a quadratic non-residue modulo $p$. $G\in\mathfrak{U}$ and $G=\lg N,x\rg$, where $N$ is a proper normal subgroup of $G$. Then
\begin{itemize*}
\rr1 $x^p\in \Omega_2(N)$.
\rr2 $G$ is regular.
\rr3 There exists $y\in G\setminus N$ such that $G=\lg N,y\rg$ and $y^p=d$.
\end{itemize*}
\end{lemma}
\demo (1) Let $b=c^p$ and $M=\lg a,b,d\rg$. Then
$$M=\lg a,b,d\mid a^{p^2}=b^{p^2}=d^{p^2}=1,[a,b]=d^{p},[d,a]=b^{\alpha p}d^{\beta p},[d,b]=1\rg.$$
Since $M=\Omega_2(N)$, $M\trianglelefteq G$.
Let $H=\lg M,x\rg$. Then, by Lemma \ref{B1lemma}, $H$ is metabelian and
 \begin{equation}\label{4.15}
[b^p,x]=[b,x]^p=[d^p,x]=[d,x]^p=1.
\end{equation}
Since $[a^{p^2},x]=1$, by Lemma \ref{regular1}, $[a^p,x^p]=1$. By Lemma \ref{B1lemma} (4), $x^p\in M$.

\medskip

(2)  Since $|G:\mho_1(G)|\le |G:\mho_1(N)|=p^4<p^p$, by Lemma \ref{regular} (3), $G$ is regular.

\medskip

(3) By Lemma \ref{B1lemma} (5), $x^p\in \lg a^p,b,d\rg\setminus\lg a^p,b^p,d^p\rg$.
Hence we may let $$x^p=a^{i_1p}b^{j_1}d^{k_1}=a^{i_1p}c^{j_1p}d^{k_1}, \mbox{where}\ p\nmid j_1\ \mbox{or}\ p\nmid k_1.$$ Since $[c,x^p]\in N'$, by Lemma \ref{regular1},
\begin{equation}\label{4.17}
[c,x]^p\in N'\ \mbox{and}\ [c^p,x]\in N'.
\end{equation}
By \cite[III 1.11]{Hup}, $\lg c,x\rg'=\lg [c,x]^g\mid g\in\lg c,x\rg\rg$. It follows from (\ref{4.17}) and Lemma \ref{regular} (5) that $\exp(\lg c,x\rg'/N')=p$. Hence
\begin{equation}\label{4.18}
\mho_1(\lg c,x\rg')\le N'.
\end{equation}
Since $G$ is regular, there exists $z\in \lg c,x\rg'$ such that $(xc^{-j_1})^p=a^{i_1p}d^{k_1}z^p$. By {\rm (\ref{4.18})}, $z^p\in N'=\lg a^p,d,c^{p^2}\rg$. Replacing $x$ with $xc^{-j_1}$, we may assume that $x^p=a^{i_2p}c^{j_2p^2}d^{k_2}$. Since $[a,x^p]\in M'$, by Lemma \ref{regular1},
\begin{equation}\label{4.20}
[a,x]^p\in M'\ \mbox{and}\ [a^p,x]\in M'.
\end{equation}
By \cite[III 1.11]{Hup}, $\lg a,x\rg'=\lg [a,x]^g\mid g\in\lg a,x\rg\rg$. It follows from (\ref{4.20}) and Lemma \ref{regular} (5) that $\exp(\lg a,x\rg'/M')=p$. Hence
\begin{equation}\label{4.21}
\mho_1(\lg a,x\rg')\le M'.
\end{equation}
Since $G$ is regular, there exists $z\in \lg a,x\rg'$ such that $(xa^{-i_2})^p=c^{j_2p^2}d^{k_2}z^p$. By {\rm (\ref{4.21})}, $z^p\in M'=\lg c^{p^2},d^p\rg$. Replacing $x$ with $xa^{-i_2}$, we may assume that $x^p=c^{j_3p^2}d^{k_3}$.
By \cite[III 1.11]{Hup}, $\lg b,x\rg'=\lg [b,x]^g\mid g\in\lg b,x\rg \rg$. It follows from (\ref{4.15}) and Lemma \ref{regular} (5) that $\exp(\lg b,x\rg')=p$. Since $G$ is regular, there exists $z\in \lg b,x\rg'$ such that $(xb^{-j_3})^p=d^{k_3}z^p=d^{k_3}$.  Replacing $x$ with $xb^{-j_3}$, we may assume that $x^p=d^{k_3}$.
By Lemma \ref{B1lemma} (4), $[a^p,x]\ne 1$. By lemma \ref{regular1}, $[a,x^p]\ne 1$. Hence $p\nmid k_3$.  Let $y=x^{k_3^{-1}}$. Then $G=\lg N,y\rg$ and $y^p=d$.\qed

\begin{lemma}\label{4.5}
Let $G\in\mathfrak{U}$. If $G$ contains a maximal subgroup which is isomorphic to the group {\rm (C1)}, then $G$ is
\begin{itemize*}
\item[{\rm(C2)}]\ $\lg a, b, c\mid a^{p^3}=b^{p^3}=c^{p^2}=1,[a,b]=c,[c,b]=a^{\alpha\gamma p+ip^2}b^{jp^2}c^{\alpha\gamma p},[a,c]=a^{-\frac{p+1}{2}\alpha\gamma p^2}b^{\gamma p+kp^2}\\ c^{-\gamma p},[a,b^p]=a^{-\frac{p+1}{2}\alpha\gamma p^2}c^p,
[a^p,b]=b^{-\frac{p-1}{2}\gamma p^2}c^p\rg$, where $\gamma=1$ or $-\alpha$,  and $-\alpha$ is a fixed non-residue modulo $p$.
\end{itemize*}
\end{lemma}
\demo Let $N$ be a maximal subgroup which is isomorphic to the group {\rm (C1)}. Then
$$N=\lg a,c,d\mid a^{p^2}=c^{p^3}=d^{p^2}=1,[a,c]=d,[d,a]=c^{\alpha p^2}d^{\beta p},[d,c]=a^{\gamma p}d^{\delta p}\rg,$$ where $p\nmid \gamma$, $\beta^2-4\alpha$ is a quadratic non-residue modulo $p$.

Firstly, we consider the case of $p\mid\beta$. If $\gamma$ is a quadratic residue modulo $p$, then there exists $w$ such that $\gamma\equiv w^2(\mod p)$. Replacing $c,d$ with $c^{w^{-1}}$, $d^{w^{-1}+\delta\binom{w^{-1}}{2}p+\gamma\binom{w^{-1}}{3}p}a^{\gamma\binom{w^{-1}}{2}p}$, respectively, we have $[a,c]=d$, $[d,a]=c^{\alpha p^2}$, and
$[d,c]\equiv a^p(\mod\lg d^p\rg)$. Without loss of generality, we may assume that $[d,c]=a^pd^{\delta p}$.
If $\gamma$ is a quadratic non-residue modulo $p$, then there exists $w$ such that $\gamma\equiv-\alpha w^2(\mod p) $. By similar calculations, we have $[a,c]=d$, $[d,a]=c^{\alpha p^2}$, and $[d,c]=a^{-\alpha p}d^{\delta p}$.
Thus, for $p\mid \beta$, we have $\gamma=1$ or $-\alpha$.

Next, take $x\in G\setminus N$. Then $G=\lg N,x\rg$. By Lemma \ref{C1lemma}, $G$ is regular and we may assume that
\begin{equation}\label{4.24}
x^p=d.
\end{equation}
Let $b=c^p$ and $M=\Omega_2(N)=\lg a,b,d\rg$. Then
$$M=\lg a,b,d\mid a^{p^2}=b^{p^2}=d^{p^2}=1,[a,b]=d^{p},[d,a]=b^{\alpha p}d^{\beta p},[d,b]=1\rg.$$
Since $N/M$ and $M/\Phi(N)$ are chief factors of $G$, $[c,x]\in M$ and $[a,x]\in \Phi(N)$. Hence we may let
$$[c,x]=a^{i_1}c^{j_1p}d^{k_1}\ {\mbox{and}} \ [a,x]=a^{i_2p}c^{j_2p}d^{k_2}.$$ Note that $\lg a,x\rg$ is metabelian. By calculation,
$$[a,x^p]=[a,x]^p[a,x,x]^{p\choose 2}[a,x,x,x]^{p\choose 3}\dots [a,px]=[a,x]^p=c^{j_2p^2}d^{k_2p}.$$
By (\ref{4.24}),  $[a,x^p]=[a,d]=c^{-\alpha p^2}d^{-\beta p}.$ It follows that
$$j_2\equiv -\alpha(\mod p)\ {\mbox{and}}\ k_2\equiv -\beta(\mod p).$$
By calculation, $$[d,c]^x=[d,c^x]=[d,ca^{i_1}c^{j_1p}d^{k_1}]=a^{\gamma p}d^{\delta p}c^{i_1\alpha p^2}d^{i_1\beta p}.$$
Since $[d,c]=a^{\gamma p}d^{\delta p}$, we also have $$[d,c]^x=(a^{\gamma p}d^{\delta p})^x=((a^p)^x)^{\gamma}d^{\delta p}=a^{\gamma p}c^{j_2\gamma p^2}d^{k_2\gamma p}d^{\delta p}.$$
It follows that $c^{j_2\gamma p^2}d^{k_2\gamma p}=c^{i_1\alpha p^2}d^{i_1\beta p}$. Hence $k_2\gamma\equiv i_1\beta(\mod p) \ {\mbox{and}}\   j_2\gamma \equiv i_1\alpha\ (\mod p).$
Next, by calculation,
\begin{eqnarray*}
  d^x &=& [a,c]^x=[a^x,c^x]=[aa^{i_2p}c^{j_2p}d^{k_2},ca^{i_1}c^{j_1p}d^{k_1}]\\
  &= & dc^{(i_1-k_1+i_1k_2)\alpha p^2}d^{(j_1+i_2+i_1\beta-k_1\beta+i_1k_2\beta-i_1j_2)p}[d^{k_2},c]\\
  & \equiv & dc^{(i_1-k_1+i_1k_2)\alpha p^2}a^{k_2\gamma p}\ (\mod \lg d^p\rg)
\end{eqnarray*}
By (\ref{4.24}), $d^x=d$. Hence $p\mid k_2\gamma$.
Since $p\nmid \gamma$, we have $p\mid k_2$. Thus $p\mid \beta$.
Consequently, $d=d^x=dc^{(i_1-k_1)\alpha p^2}d^{(j_1+i_2-i_1j_2)p}.$ It follows that $p\mid (i_1-k_1)\alpha$ and $p\mid j_1+i_2-i_1j_2$.
Since $\beta^2-4\alpha$ is a quadratic non-residue modula $p$ and $p\mid \beta$, $-\alpha$ is a quadratic non-residue modulo $p$. Hence $p\mid i_1-k_1$. 
Therefore we may assume that $[a,x]=a^{\alpha\gamma p-j_1p}c^{-\alpha p+j_{2}p^2}d^{k_2p},
[c,x]=a^{-\gamma+i_1p}c^{j_1p}d^{-\gamma+k_1p}.$

Since $\mho_1(N)/\Omega_1(\mho_1(N))$ is a chief factor of $G$, we have $[c^p,x]\in \Omega_1(\mho_1(N))$. Thus we may assume that $[c^p,x]=a^{i_1'p}c^{j_1'p^2}d^{k_1'p}$.  Next, by calculation,
\begin{eqnarray*}
  [c,x,x^n] &=& [a^{-\gamma+i_1p}c^{j_1p}d^{-\gamma+k_1p},x^n] \\
  &=& a^{-\alpha\gamma^2np+j_1\gamma np+\alpha i_1'\gamma\binom{n}{2}p+i_1'j_1np}d^{-\gamma nk_2p+\alpha k_1'\gamma\binom{n}{2}p+
   \alpha n\binom{-\gamma}{2}p+k_1'j_1np}\\
  & & c^{\alpha\gamma np-\gamma nj_2p^2+\alpha^2\gamma^2\binom{n}{2}p^2-j_1\alpha\gamma\binom{n}{2} p^2
   +\alpha j_1'\gamma\binom{n}{2}p^2-\alpha^2i_1'\gamma\binom{n}{3}p^2-\alpha i_1np^2-i_1'j_1\alpha\binom{n}{2}p^2+j_1'j_1np^2}
\end{eqnarray*}
Hence \begin{eqnarray*}
    [c,x^p] &=& [c,x][c,x]^{x}[c,x]^{x^2} \cdots [c,x]^{x^{p-1}}  \\
     &=&  (a^{-\gamma+i_1p}c^{j_1p}d^{-\gamma+k_1p})^p\prod \limits _{n=1}^{p-1} [c,x,x^n]\\
     &=&  a^{-\gamma p}c^{j_1p^2+\frac{p-1}{2}\alpha\gamma p^2}d^{-\gamma p}.
\end{eqnarray*}
By a similar argument, we have $[c^p,x]=a^{-\gamma p}c^{j_1p^2}d^{-\frac{p+1}{2}\gamma p}.$ Note that $[c,x^p]=[c,d]=a^{-\gamma p}d^{-\delta p}$. Hence $\gamma\equiv \delta~(\mod p)$ amd $j_1\equiv -\frac{p-1}{2}\alpha\gamma ~(\mod p).$
So we may assume that $$[a,x]=a^{\frac{p+1}{2}\alpha\gamma p}c^{-\alpha p+j_2p^2}d^{k_2p},\ \ [c,x]=a^{-\gamma+i_1p}c^{-\frac{p-1}{2}\alpha\gamma p+j_1p^2}d^{-\gamma+k_1p},$$ $$[c^p,x]=a^{-\gamma p}c^{-\frac{p-1}{2}\alpha\gamma p^2}d^{-\frac{p+1}{2}\gamma p}.$$

Finally,  let $a_1=c$, $b_1=x$, $c_1=a^{-\gamma+i_1p}c^{-\frac{p-1}{2}\alpha\gamma p+j_1p^2}d^{-\gamma+k_1p}$. Then
\begin{eqnarray*}
[a_1,b_1]&=&c_1,\\
{[c_1,b_1]}&\equiv& a^{-\alpha r^2p}c^{-\frac{p-1}{2}\alpha^2\gamma^2} p^2c^{\alpha\gamma p+(-j_2\gamma-\alpha i_1+\frac{(p-1)^2}{4}\alpha^2\gamma^2+\frac{p-1}{2}\alpha^2\gamma^2) p^2}(\mod \lg d^p\rg)\\
&\equiv& a_1^{\alpha\gamma p-(j_2\gamma+\alpha i_1-\frac{(p-1)^2}{4}\alpha^2\gamma^2) p^2}c_1^{\alpha\gamma p}(\mod \lg b_1^{p^2}\rg),\\
{[a_1,c_1]}&=&[c,a^{-\gamma+i_1p}c^{-\frac{p-1}{2}\alpha\gamma p+j_1p^2}d^{-\gamma+k_1p}]\\
&\equiv&d^{\gamma}c^{-\alpha\binom{-\gamma}{2}p^2}a^{\gamma^2 p}(\mod \lg d^p\rg)\\
&\equiv&a_1^{-\frac{p+1}{2}\alpha\gamma p^2}b_1^{\gamma p}c_1^{-\gamma p}(\mod \lg b_1^{p^2}\rg),\\
{[a_1,b_1^p]}&=&a_1^{-\frac{p+1}{2}\alpha\gamma p^2}c_1^p,\\
{[a_1^p,b_1]}&=&b_1^{-\frac{p-1}{2}\gamma p^2}c_1^p.
\end{eqnarray*}
Moreover, without loss of generality, we may assume that $[c_1,b_1]=a_1^{\alpha\gamma p+ip^2}b_1^{jp^2}c_1^{\alpha\gamma p}$,
$[a_1,c_1]=a_1^{-\frac{p+1}{2}\alpha\gamma p^2}b_1^{\gamma p+kp^2}c_1^{-\gamma p}$. In summary, $G$ is a group of Type (C2).\qed

\begin{lemma}\label{4.6}
Let $G\in\mathfrak{U}$. No maximal subgroup of \(G\) is isomorphic to the group ${\rm(C2)}$.
\end{lemma}
\demo Let $M \lessdot G$, and $M \cong$\ (C2).
By computation, we have
$$M'=\langle a^p,b^p,c\rangle,\ M_3=\langle a^p,b^p,c^p\rangle,\ M_4=\langle a^{p^2},b^{p^2},c^p\rangle,\ M_5=Z(M)=\langle a^{p^2},b^{p^2}\rangle.$$
Choose  $x\in G\setminus M$ arbitrarily. Then
$G=\langle a,b,c,x\rangle$ and \(x^p\in M\).

Since \(M'/M_3\) is a chief factor of \(G\), we have \([c,x]\in M_3\). Let $[c,x]=a^{i_3p}b^{j_3p}c^{k_3p}$.
Then $$[c,xb^{\gamma^{-1}(-\alpha)^{-1}i_3}a^{\gamma^{-1}j_3}]\equiv 1(\mod{M_4}).$$
So we may assume that $[c,x]=a^{i_3p^2}b^{j_3p^2}c^{k_3p}$.
Replacing $x$ with  $xb^{\gamma^{-1}(-\alpha)^{-1}i_3p}a^{\gamma^{-1}j_3p}$, we have $[c,x]=c^{k_3p}$. It follows that $[c^p,x]=1$.
%
Let $H=\langle c,x\rangle$. Then $H'=\langle c^{k_3p}\rangle$. So $H$ is abelian or minimal non-abelian. It follows that $x^p\in C_M(c)=\langle a^{p^2},b^{p^2},c\rangle.$
Therefore we may write $x^p=a^{rp^2}b^{sp^2}c^t$. Since \(G'\le M\), we may let
$$[a,x]=a^{i_1}b^{j_1}c^{k_1},\qquad [b,x]=a^{i_2}b^{j_2}c^{k_2}.$$
Since $\overline M=M/M_4\cong\langle \bar a,\bar b\rangle$, we have $d(\overline M)=2$. Then $\overline M''\le \overline M_5=1.$
Hence $\overline M$ is metabelian. By computation,
\begin{eqnarray*}
[a,x,a^u]
&=&[a^{i_1}b^{j_1}c^{k_1},a^u]\\
&\equiv&[b^{j_1},a^u]^{c^{k_1}}[c^{k_1},a^u](\mod M_4)\\
&\equiv&c^{-j_1u}a^{\gamma (-\alpha)\binom{j_1}{2}up}
b^{\gamma j_1\binom{u}{2}p-\gamma k_1up}(\mod M_4).
\end{eqnarray*}
Hence \begin{eqnarray*}
[a^p,x]
&=&[a,x]^{a^{p-1}}[a,x]^{a^{p-2}}\cdots[a,x]^a[a,x]\\
&\equiv&(a^{i_1}b^{j_1}c^{k_1})^p\prod_{u=1}^{p-1}
c^{-j_1u}a^{\gamma (-\alpha)\binom{j_1}{2}up}
b^{\gamma j_1\binom{u}{2}p-\gamma k_1up}(\mod M_4)\\
&\equiv&(a^{i_1}b^{j_1}c^{k_1})^p(\mod M_4)\\
&\equiv&a^{i_1p}b^{j_1p}(\mod M_4).
\end{eqnarray*}
Similarly, we have $[b^p,x]\equiv a^{i_2p}b^{j_2p}(\mod M_4)$.

By Lemma \ref{Hall-Witt}, $[a,c,x^a][x,a,c^x][c,x,a^c]=1.$  Note that
$$[a,c,x^a]\equiv[b^{\gamma p},xc^{-k_1}b^{-j_1}a^{-i_1}]
\equiv a^{\gamma i_2p}b^{\gamma j_2p}(\mod M_4),$$
$$
[x,a,c^x]\equiv[c^{-k_1}b^{-j_1}a^{-i_1},c]
\equiv a^{\gamma \alpha j_1p}b^{-\gamma i_1p}(\mod M_4),$$
$$[c,x,a^c]\equiv1(\mod M_4).$$
Thus $a^{\gamma i_2p+\gamma \alpha j_1p}b^{\gamma j_2p-\gamma i_1p}\equiv1(\mod M_4).$ Since $p\nmid \gamma$, we have
\begin{equation}\label{4.16}
i_2\equiv -\alpha j_1(\mod p),\qquad j_2\equiv i_1(\mod p).
\end{equation}
Let \(\overline G=G/M'\). Then $\overline G=\langle \bar a,\bar b,\bar x\rangle,$
$[\bar a,\bar x]=\bar a^{i_1}\bar b^{j_1}$, and $[\bar b,\bar x]=\bar a^{i_2}\bar b^{j_2}.$
If $i_1 j_2-i_2 j_1 \equiv 0(\mod p),$
then $\langle\bar a,\bar b\rangle\le \overline G'$.
Hence $M=\langle a,b,c\rangle\le G'$,
a contradiction. Therefore
$i_1j_2-i_2j_1\equiv0(\mod p).$
From (\ref{4.16}),  we get $-\alpha j_1^2\equiv i_1^2\pmod p.$ Since $-\alpha$ is a quadratic non-residue modulo $p$,  we have
$p\mid i_1$, and  $p\mid j_1.$
It follows that $p\mid i_2$, and $p\mid j_2.$
Hence we may assume that
$$[a,x]=a^{i_1p}b^{j_1p}c^{k_1},\qquad
[b,x]=a^{i_2p}b^{j_2p}c^{k_2}.$$
By Lemma \ref{Hall-Witt}, $[a,b,x^a][x,a,b^x][b,x,a^b]=1.$ Note that
$$[a,b,x^a]\equiv[c,xc^{-k_1}b^{-j_1p}a^{-i_1p}]\equiv1(\mod M_4),$$
$$[x,a,b^x]\equiv[c^{-k_1}b^{-j_1p}a^{-i_1p},
ba^{i_2p}b^{j_2p}c^{k_2}]\equiv a^{-\gamma\alpha k_1p}(\mod M_4),$$
$$[b,x,a^b]\equiv[a^{i_2p}b^{j_2p}c^{k_2},a]\equiv b^{-\gamma k_2p}(\mod M_4).$$
Thus $a^{-\gamma\alpha k_1p} b^{-\gamma k_2p}\equiv1(\mod M_4)$. Since \(p\nmid \gamma\), we have $p\mid k_1,$ and $p\mid k_2.$
Hence we may assume that $$[a,x]=a^{i_1p}b^{j_1p}c^{k_1p},\qquad
[b,x]=a^{i_2p}b^{j_2p}c^{k_2p}.$$
Moreover, by calculation, $\lg a,x\rg$ is metabelian. 
By Lemma \ref{xu}, $$[a,x^p]=[a,x]^p[a,x,x]^{\binom{p}{2}}[a,x,x,x]^{\binom{p}{3}}\cdots[a,px]=[a,x]^p=a^{i_1p^2}b^{j_1p^2}.$$
On the other hand,
$$[a,x^p]=[a,a^{rp^2}b^{sp^2}c^t]
=a^{\gamma\frac{p+1}{2}(-\alpha)tp^2-\gamma^2\alpha\binom{t}{2}p^2}
b^{\gamma tp+ktp^2}c^{-\gamma tp}.$$
Therefore, $$a^{i_1p^2}b^{j_1p^2}=a^{\gamma\frac{p+1}{2}(-\alpha)tp^2-\gamma^2\alpha\binom{t}{2}p^2}
b^{\gamma tp+ktp^2}c^{-\gamma tp}.$$
Hence $p\mid t$,  $p\mid i_1$, and $j_1p\equiv \gamma t(\mod p^2)$. Thus we may assume that $$[a,x]=a^{i_1p^2}b^{j_1p}c^{k_1p},
\qquad
x^p=a^{rp^2}b^{sp^2}c^{\gamma^{-1}j_1p}.$$

By a similar argument, we may assume that $[b,x]=a^{i_2p}b^{j_2p^2}c^{k_2p}.$ Next, $[a,b]^x=c[c,x]=cc^{k_3p}$. On the other hand, $[a,b]^x=[a^x,b^x]
=ca^{\gamma \alpha j_1p^2+\gamma \alpha k_1p^2}b^{\gamma k_2p^2-\gamma i_2p^2}.$
Hence $p\mid k_3.$ It follows that $[c,x]=1.$  Note that $[a,x]=a^{i_1p^2}b^{j_1p}c^{k_1p}$. We have $[a^p,x]=b^{j_1p^2}$. Let $H=\langle a^p,c\rangle.$
Since $[a^p,xc^{-\gamma^{-1}j_1}]=[c,xc^{-\gamma^{-1}j_1}]=1$, we have $xc^{-\gamma^{-1}j_1}\in C_G(H)=Z(H)\le M$, a contradiction. Therefore no extension can give a group satisfying the conditions.\qed

\begin{theorem}\label{4.7}
Let $G$ be a $\mathfrak{U}$-group. If $G$ contains a proper subgroup which is isomorphic to the group ${\rm(B1)}$, then $G$ is one of the groups ${\rm(C1)}$ and ${\rm(C2)}$.
\end{theorem}
\demo We use induction on $|G|$. Let $N$ be the proper subgroup which is isomorphic
to the group (B1), and $M$ a maximal subgroup which contains $N$. If $M=N$, then,
by Lemma \ref{I1}, $G$ is the group (C1). Hence we
assume from now on that $N<M$.
By induction, $M$ is one of the groups listed in the theorem. By Lemma \ref{4.6}, $M$ is not the group (C2). Hence $M$ is the group (C1). By Lemma \ref{4.5}, $G$ is the group
(C2). Thus the conclusion holds.\qed

\section {Extension of the group (B2)}

In this section, we need another class of $p$-groups. Following \cite{W2017}, a finite $p$-group $G$ is called a $\mathcal{P}$-group if the centers of all its non-abelian subgroups coincide. $\mathcal{P}$-groups  are very closely related to $\mathfrak{U}$-groups.

\begin{lemma}{\rm \cite[Theorem 4.1]{AQZ}}\label{p and u}
\begin{itemize*}
\item[{\rm(1)}] If $G$ is a $\mathcal{P}$-group, then $G$ is also a $\mathfrak{U}$-group.
\item[{\rm(2)}] If $G$ is a $\mathfrak{U}$-group and $G$ has an abelian maximal subgroup, then $G$ is also a $\mathcal{P}$-group.
\end{itemize*}
\end{lemma}

For convenience, we use $\mathcal{M}_n(c)$ to denote the following group:

\medskip

$\lg a_{1}, a_{2}, b\mid a_{1}^{p^2}= a_{i}^{p^{q+1}}=
a_{j}^{p^q}=b^{p^n}=1, a_{1}^{p}=a_{r+1}^{p^{q}},
[a_{1},b]=b^{p^{n-1}}, [a_{k}, b]=a_{k+1}, [a_{p},
b]=\prod\limits_{t=2}^{p}a_{t}^{-\left(p\atop {t-1}\right)}, [a_{u},
a_{v}]=1\rg$, where $2\leq c=(p-1)q+r$, $1\leq
r\leq p-1$, $2\leq i\leq r+1$, $r+2\leq j\leq p$, $2\leq k\leq p-1$,
$1\leq u, v\leq p$, $n\geq2$.

\medskip

Note that $\mathcal{M}_n(2)$ is just the group (B2). By the proof of \cite[Theorem 3.2]{W2017}, we have the following result.

  \begin{lemma}
\label{p5.2}
  $(1)$ $\mathcal{M}_n(c)$ is a $\mathcal{P}$-group, and has an abelian maximal subgroup.

$(2)$ Let $G$ be a $\mathcal{P}$-group. If $G$ contains a maximal subgroup which is isomorphic to $\mathcal{M}_n(c)$, then $G\cong \mathcal{M}_n(c+1).$
\end{lemma}

\begin{lemma}\label{B2}
Let $G\in\mathfrak{U}$. If $G$ contains a maximal subgroup which is isomorphic to the group ${\rm(B2)}$, then $G$ is one of the following groups$:$
\begin{itemize*}
\item[{\rm(1)}] $\mathcal{M}_n(3)=\lg a_1,a_2,a_3, b\mid a_1^{p^2}=a_2^p=a_3^p=b^{p^n}=1,[a_1,b]=b^{p^{n-1}}, [a_2,b]=a_3,[a_3,b]=a_1^p,[a_1,a_2]=[a_1,a_3]=[a_2,a_3]=1\rg;$

\item[{\rm(D2)}] $\lg a,c,d\mid a^{p^2}=c^{p^2}=d^{p^2}=1,[a,c]=d,[d,c]=c^{p}d^{up},[a,d]=a^{p}d^{tp}\rg$.
\end{itemize*}
\end{lemma}
\demo
Let $M$ be a maximal subgroup which is isomorphic to the group (B2). Then
 $$M=\lg a,b,c\mid a^{p^n}=b^{p^2}=c^p=1,[a,b]=a^{p^{n-1}},[c,a]=b^p,[c,b]=1\rg.$$
Since $A:=\lg a^p,b,c\rg$ is the unique abelian maximal subgroup of $M$, $A$ is a characteristic subgroup of $M$. Thus $A\unlhd G$.
Noting that $G/A$ has order $p^2$, we get $G'\leq A$. Hence $G$ is metabelian.
Take $x\in G\setminus M$. Then $G=\lg x,a,b,c\rg$ and $x^p\in M$. Since $|G:\mho_1(G)|\le |G:\mho_1(M)|=p^4<p^p$, by Lemma \ref{regular} (3), $G$ is regular.
Since $[c^p,x]=1$, by Lemma \ref{regular1}, $[c,x]^p=[c,x^p]=1$. Hence
\begin{equation}\label{5.2}
x^p\in C_M(c)=A.
\end{equation}
Since $\O_1(M)/M'$ is a chief factor of $G$, we have
\begin{equation}\label{5.3}
[c,x]\in M'=\lg a^{p^{n-1}},b^p\rg.
\end{equation}
By (\ref{5.2}), $[b,x^p]=1$. Hence, by Lemma \ref{regular1}, we have $[b,x]^p=[b^p,x]=1.$ Thus
\begin{equation}\label{5.5}
[b,x]\in\Omega_1(A)=\lg a^{p^{n-1}},b^p,c\rg.
\end{equation}
Since $[a,x^p]\in M'$, by Lemma \ref{regular1},
\begin{equation}\label{5.6}
[a,x]^p\in M'\ \mbox{and}\ [a^p,x]\in M'.
\end{equation}
Noting that $\exp(M')=p$, we have $[a^{p^2},x]=1$.


\medskip

{\bf Case 1.}
$[a^p,x]=1$.

\medskip

By Lemma \ref{regular1},

\begin{equation}\label{5.8}
[a,x^p]=[a,x]^p=1.
\end{equation}
By (\ref{5.2}), $x^p\in C_A(a)=\lg a^p,b^p\rg$. Hence we may let $x^p=a^{ip}b^{jp}$. Next, by \cite[III 1.11]{Hup}, $$\lg a^ib^j,x\rg'=\lg [a^ib^j,x]^g\mid g\in\lg a^ib^j,x\rg\rg.$$ It follows from (\ref{5.5}), (\ref{5.8}) and Lemma \ref{regular} (5) that $\exp(\lg a^ib^j,x\rg')=p$. Since $G$ is regular, there exists $z\in \lg a^ib^j,x\rg'$ such that $(x(a^{i}b^j)^{-1})^p=z^p=1$. Replacing $x$ with $x(a^{i}b^j)^{-1}$, we may assume that $x^p=1$.
We claim that $[c,x]=1$. Otherwise, setting $K=\lg c,x\rg$, $K$ is minimal non-abelian. Hence $Z(K)=\Phi(K)=K'=\lg [c,x]\rg$, which contradicts $a^p,b^p\in C_G(K)=Z(K)$.
We also claim that $[b,x]=1$. Otherwise, setting $K=\lg b,x\rg$, $K$ is minimal non-abelian. Hence $Z(K)=\Phi(K)=\lg b^p,[b,x]\rg$, which contradicts $a^p,b^p,c\in C_G(K)=Z(K)$.

Now we prove that $G$ has an abelian maximal subgroup $\lg A,x\rg$. By Lemma \ref{p and u}, $G$ is also a $\mathcal{P}$-group. By Lemma \ref{p5.2}, $G\cong \mathcal{M}_n(3)$. Thus $G$ is the group (1).

\medskip

{\bf Case 2.} $[a^p,x]\ne 1$ and $n\ge 3$.

\medskip

By (\ref{5.2}), we may let $x^p=a^{i_1p}b^{j_1}c^{k_1}$. By \cite[III 1.11]{Hup}, $\lg a,x\rg'=\lg [a,x]^g\mid g\in\lg a,x\rg\rg$. It follows from (\ref{5.6}) and Lemma \ref{regular} (5) that $\exp(\lg a,x\rg'/M')=p$. Hence
\begin{equation}\label{5.15}
\mho_1(\lg a,x\rg')\le M'.
\end{equation}
Since $G$ is regular, there exists $z\in \lg a,x\rg'$ such that $(xa^{-i_1})^p=b^{j_1}c^{k_1}z^p$. By {\rm (\ref{5.15})}, $z^p\in M'=\lg a^{p^{n-1}},b^p\rg$. Replacing $x$ with $xa^{-i_1}$, we may assume that $x^p=b^{j_1}c^{k_1}a^{sp^{n-1}}b^{tp}$. Noting that $n\ge 3$ and replacing $x$ with $xa^{-sp^{n-2}}$, by an argument similar to the above, we may assume that $x^p=b^{j}c^{k}$. By calculation,
$$[a^p,x]=[a,x]^p=[a,x^p]=a^{jp^{n-1}}b^{kp}.$$
If $p\mid k$, then $x^p=b^j$ and $[a^p,x]=a^{jp^{n-1}}$. By (\ref{5.3}), we may let $[c,x]=a^{sp^{n-1}}b^{tp}$. Hence $[c,a^{-t}x]=a^{sp^{n-1}}$. Let $K=\lg c,a^p,a^{-t}x\rg$. Then $d(K)=3$ and $|K'|=p$, which contradicts Theorem \ref{p4'}.
Hence $p\nmid k$.
By (\ref{5.5}), we may let $[b,x]=a^{up^{n-1}}b^{vp}c^w$. Since $G$ is metabelian, by Lemma \ref{Hall-Witt}, we have $$[b,x,a][x,a,b][a,b,x]=1.$$ Note that $[x,a,b]=[a,b,x]=1$. We have $[b,x,a]=1$. Hence $p\mid w$ and we have $[b,x]=a^{up^{n-1}}b^{vp}$.
Let $K=\lg b,a^p,a^{u-k^{-1}jv}x\rg$. Then $d(K)=3$ and $|K'|=p$, which contradicts Theorem \ref{p4'}.

\medskip

{\bf Case 3.} $[a^p,x]\ne 1$ and $n=2$.

By calculation, we have $$[a^p,x]=[a,x]^p=[a,x^p]\in \mho_1(A)=\lg b^p\rg.$$ It follows that $x^p\in\lg a^p,b^p,c\rg$. Let $x^p=a^{ip}b^{jp}c^k$. Then $p\nmid k$ since $[a,x^p]\ne 1$.
Hence
$c\in \mho_1(G)\le \Phi(G)$. Since $[a,x]\in G'\leq A$, we may assume that $[a,x]=a^{i_1p}b^{j_1}c^{k_1}$. Note that $[a,x]^p=[a^p,x]\ne 1$. We have $p\nmid j_1$.
It follows that $b\in\Phi(G)$ and $G=\lg a,x\rg$. Let $d=a^{i_1p}b^{j_1}c^{k_1}$. Note that $$\lg d^p\rg=\lg b^p\rg\ \mbox{and}\ [d,a]\not\in\lg d^p\rg.$$ Replacing $x$ with a suitable power of $x$ when necessary, we may assume that
\begin{equation}\label{5.23}
[d,a]=[a,x,a]\equiv a^{-p}\ (\mod \lg b^{p}\rg).
\end{equation}
Since $[x,a,d]=1$, by Lemma \ref{Hall-Witt}, we have
\begin{equation}\label{5.24}
[d,x,a]=[a,d,x]^{-1}=[d,a,x]=[a^{-p},x]=d^{-p}.
\end{equation}
Since $[d,x]\in \lg a^p,b^p,c\rg=\lg a^p,b^p,x^p\rg$, we have $[d,x,x]\in \lg d^p\rg$. Assume $[d,x,x]=d^{ip}$. By calculation, $$[d,a^{2^{-1}i}x,a^{2^{-1}i}x]=[d,x,x][d,a,x]^{2^{-1}i}[d,x,a]^{2^{-1}i}=1.$$ Replacing $x$ with $a^{2^{-1}i}x$, we may assume that
\begin{equation}\label{5.25}
[d,x,x]=1.
\end{equation}
By (\ref{5.23}), we may assume that
$[a,d]=a^{p}d^{tp}$. By (\ref{5.24}) and (\ref{5.25}), we may assume that
$[d,x]=x^{p}d^{up}.$
 Now $G=\lg a,x\rg$ has the following definition relations:
$$a^{p^2}=x^{p^2}=d^{p^2}=1,[a,x]=d,[a,d]=a^pd^{tp},[d,x]=x^pd^{up}.$$
Replacing $x$ with $c$, we get the group (D2).\qed

\subsection{Extension of the group (D2)}

\begin{lemma}\label{D2theorem}
 Suppose that $$N=\lg a,c,d\mid a^{p^2}=c^{p^2}=d^{p^2}=1,[a,c]=d,[d,c]=c^{p}d^{up},[a,d]=a^{p}d^{tp}\rg,$$ $G\in\mathfrak{U}$ and $N\le G$. Then
$|G|\le p^7$.
\end{lemma}
\demo Suppose the conclusion is not true, and let $G$ be a minimal counterexample. Then $|G|=p^8$. Take a maximal subgroup $M$ of $G$ such that $N\le M$. Then $N$ is maximal in $M$. We get a contradiction in several steps.

\medskip

\noindent {\bf Step 1.} $M$ is regular, and there exists $x\in M\setminus N$ such that $x^p=1$ and $[N',x]=1$.
\medskip

Since $|M:\mho_1(M)|\le |M:\mho_1(N)|=p^4< p^p$, by Lemma \ref{regular} (3), $M$ is regular.
Since
$\Omega_1(N')=\lg d^p,a^p,c^p\rg$ and $\lg d^p\rg=\mho_1(N')$, we have $\lg d^p\rg\unlhd M$ and $\lg d^p,a^p,c^p\rg\unlhd M$.
Let $B$ be a normal subgroup of order $p^2$ such that $\lg d^p\rg<B<\lg a^p,c^p,d^p\rg$. Without loss of generality, we may assume that $B=\lg (ca^i)^p,d^p\rg$.

Let $x\in M\setminus N$. Then $[d^p,x]=1$ and $[(ca^i)^p,x]\in \lg d^p\rg$.  Let $[(ca^i)^p,x]=d^{jp}$. Replacing $x$ with $xa^j$, we have $[(ca^i)^p,x]=1$. By Lemma \ref{regular1}, $[d,x^p]=[d,x]^p=1$ and $[ca^i,x^p]=[ca^i,x]^p=1$.
Hence $x^p\in C_M(\lg d,ca^i\rg)=\lg (ca^i)^p,d^p\rg$. Let $x^p=(ca^{i})^{kp}d^{lp}=((ca^{i})^{k}d^{l})^p$.
By Lemma \ref{regular} (4), $(x(d^{-l}ca^{i})^{-k})^p=1$. Replacing $x$ with $xd^{-l}(ca^{i})^{-k}$, we have $x^p=1$.

Since $[a,x^p]=[c,x^p]=1$, by Lemma \ref{regular1}, $[a^p,x]=[c^p,x]=1$. Let $K=\lg d,x\rg$. If $[d,x]\ne 1$, then $K$ is minimal non-abelian. Hence $Z(K)=\lg d^p,[d,x]\rg$, which contradicts that $a^p,c^p,d^p\in C_G(K)=Z(K)$.

\medskip

\noindent {\bf Step 2.} $N'$, $\lg N',x\rg$, $\lg x,a^p,c^p,d^p\rg$, $\lg a^p,c^p,d^p\rg$,  and $\lg d^p\rg$ are character subgroups of $M$, and hence are normal subgroups of $G$.

\medskip

By Step 1, $[a^p,x]=[c^p,x]=1$. So, by Lemma \ref{regular1}, we have $[a,x]^p=[c,x]^p=1$. Hence $[a,x],[c,x]\in\lg a^p,c^p,d^p\rg$ and $N'=M'\char M$.
Notice that $\lg N',x\rg=C_M(N')$, $\lg x,a^p,c^p,d^p\rg=\Omega_1(C_M(N'))$, $\lg a^p,c^p,d^p\rg=\Omega_1(N')$ and $\lg d^p\rg=\mho_1(N')$. They are character subgroups of $M$.

\medskip

\noindent {\bf Step 3.} There exist $y\in G\setminus M$ and $w\in N\setminus N'$ such that $W:=\lg N',x,w\rg\unlhd G$ and $[w^p,y]=1$.

\medskip

By Step 2, $\lg N',x\rg\unlhd G$. Hence there exists a normal subgroup $W$ of $G$ such that $\lg N',x\rg<W<M$. Without loss of generality, we may assume that
$W=\lg N',x,w\rg$ where $w\in N\setminus N'$. Since $\lg w^p,d^p\rg=\mho_1(W)\char W$, we have $\lg w^p, d^p\rg\unlhd G.$

By Step 2, $\lg d^p\rg\unlhd G$. Let $y\in G\setminus M$. Then $[w^p,y]\in \lg d^p\rg$, since $\lg w^p,d^p\rg/\lg d^p\rg$ is a chief factor of $G$.
Without loss of generality, we may assume that $w=ca^i$. Let $[w^p,y]=d^{jp}$. Replacing $y$ with $ya^j$, we have $[w^p,y]=1$.

\medskip

\noindent {\bf Step 4.} Let $L=\lg W,y\rg=\lg N',x,w,y\rg$. Then $L$ is regular.

\medskip

Since $W/\lg N',x\rg$ is a chief factor of $G$, $L'\le \lg N',x\rg$. By Step 2, $\lg N'\rg/\lg a^p, c^p,d^p\rg$ and $\lg x,a^p,c^p,d^p\rg/\lg a^p, c^p,d^p\rg$ are chief factors of $G$. It follows that $[d,y],[x,y]\in \lg a^p,c^p,d^p\rg$, and hence $L_3\le \lg a^p,c^p,d^p\rg$. By Step 3, $L_4\le \lg w^p,d^p\rg\le Z(L)$. Hence $c(L)\le 4<p$. By Lemma \ref{regular} (1), $L$ is regular.

\medskip

\noindent {\bf Step 5.} We may assume that $y^p=1$. In this case, $\lg N',x,y\rg$ is abelian and $\exp([M,y])=p$.

\medskip

By Step 3, $[w^p,y]=[d^p,y]=1$. Since $L$ is regular, by Lemma \ref{regular1}, $[w,y]^p=[w,y^p]=[d,y]^p=[d,y^p]=1$. Hence $y^p\in C_M(w,d)=\lg w^p, d^p\rg$. Let $y^p=w^{kp}d^{lp}$.
By Lemma \ref{regular} (4), $(yd^{-l}w^{-k})^p=1$. Replacing $y$ with $yd^{-l}w^{-k}$, we have $y^p=1$.

Since $\lg a^p,w^p,d^p\rg/\lg w^p,d^p\rg$ is a chief factor of $G$, $[a^p,y]\in \lg w^p,d^p\rg\le Z(L)$. If $[a^p,y]\ne 1$, then $\lg a^p,y\rg$ is minimal non-abelian and hence $Z(\lg a^p,y\rg)=\lg [a^p,y]\rg$, which contradicts $Z(L)\le C_G(\lg a^p,y\rg)=Z(\lg a^p,y\rg)$.
Hence $[a^p,y]=1$. Furthermore, $[c^p,y]=1$ since $c^p=w^pa^{-ip}$.

By Step 2, $\lg N'\rg/\lg a^p, c^p,d^p\rg$ and $\lg x,a^p,c^p,d^p\rg/\lg a^p, c^p,d^p\rg$ are chief factors of $G$. It follows that $[d,y],[x,y]\in \lg a^p,c^p,d^p\rg$. If $[d,y]\ne 1$, then $\lg d,y\rg$ is minimal non-abelian and hence $Z(\lg d,y\rg)=\lg d^p,[d,y]\rg$, which contradicts $\lg a^p,c^p,d^p\rg\le C_G(\lg d,y\rg)=Z(\lg d,y\rg)$. Hence $[d,y]=1$. A similar argument gives that $[x,y]=1$. Hence $\lg N',x,y\rg$ is abelian.

By the above argument, $[g^p,y]=1$ for any $g\in M$. Hence $((g^{-1})^{y})^p=(g^{-p})^y=g^{-p}$. By Lemma \ref{regular} (4), $[y,g]^p=((g^{-1})^yg)^p=1$. By Lemma \ref{regular} (5), $\exp([M,y])=p$.

\medskip

\noindent {\bf Step 6.} Final contradiction.

\medskip

By Step 5, $[a,y],[c,y]\in \lg x,a^p,c^p,d^p\rg$. Hence there exists $h\in N\setminus N'$ such that $[h,y]\in \lg a^p,c^p,d^p\rg$.  Since $[h,d], [h,x]\in \lg a^p,c^p,d^p\rg$, there exist $z\in \lg y,d,x\rg\setminus \lg d^p\rg$ such that $[h,z]\in \lg d^p\rg$. Without loss of generality, we may assume that $h=ca^i$, Let  $K=\lg h,a^p,z\rg$, Then $d(K)=3$ and $|K'|=p$, which contradicts Theorem \ref{p4'}.
\qed

\begin{lemma}\label{D2}
Let $G\in\mathfrak{U}$. If $G$ contains a maximal subgroup which is isomorphic to the group ${\rm(D2)}$, then $G$ is the group ${\rm (E1)}$ with $v=t=0$.
%
\end{lemma}
\demo
Let $N$ be a maximal subgroup which is isomorphic to the group (D2),
$$N=\lg a,c,d\mid a^{p^2}=c^{p^2}=d^{p^2}=1,[a,c]=d,[d,c]=c^{p}d^{up},[a,d]=a^{p}d^{tp}\rg.$$
Take $x\in G\setminus N$. By Lemma \ref{D2theorem}, $G$ is regular, $x^p=1$ and $[N',x]=1.$
Then $[a^p,x]=[c^p,x]=1$. By Lemma \ref{regular1}, $[a,x]^p=[c,x]^p=1$. Hence $[a,x],[c,x]\in\lg a^p,c^p,d^p\rg.$ Let $[x,c]=a^{i_1p}c^{j_1p}d^{k_1p}, [x,a]=a^{i_2p}c^{j_2p}d^{k_2p}.$
Replacing $x$ with $xa^{-k_1p-i_2up}c^{k_2p-i_2tp}d^{i_2}$, we have $[x,a]=c^{j_2p}, [x,c]=a^{i_1p}c^{(j_1+i_2)p}.$ 

We claim that $p\mid j_1+i_2.$ Otherwise, $$[a^x,c^x]=[ac^{-j_2p},ca^{-i_1p}c^{-(j_1+i_2)p}]=d^{1-(j_1+i_2)p},$$ which contradicts $[a^x,c^x]=[a,c]^x=d^x=d$.
So $[x,c]=a^{i_1p}$. We claim that $p\nmid i_1$. Otherwise, letting $K=\lg c,d\rg$. Since $[x,c]=[x,d]=1$, we have $x\in C_G(K)=Z(K)\leq N$, which contradicts $x\in G\setminus N$.
Similarly, we have $p\nmid j_2$.  Replacing $x$ with $x^{j_{2}^{-1}}$, we have $$[x,a]=c^p,[x,c]=a^{i_1j_2^{-1}p}, \ \mbox{where}\  p\nmid i_1j_2^{-1}.$$
%
Replacing  $a, c, d$ with $ ax^{-j_2i_1^{-1}u}, cx^{t}, dc^{-tp}a^{-up},$ respectively, we have
$$c^{p^2}=d^{p^2}=1,[a,c]=d,[d,c]=[x,a]=c^p,[a,d]=a^{p}, [x,c]=a^{i_1j_2^{-1}p},[x,d]=1.$$
Next, let $a_1=a^{i_1j_2^{-1}p}x$, $b_1=a$, $c_1=xc^{-1}$, $d_1=d^{-1}$, $k=-i_1j_2^{-1}$. Then $G$ is isomorphic to the following group:
$$\lg a_1,b_1,c_1,d_1\mid
a_1^p=b_1^{p^2}=c_1^{p^2}=d_1^{p^2}=1,[a_1,b_1]=[d_1,c_1]=c_1^{-p},\\$$$$ [a_1,c_1]=b_1^{kp}, [b_1,c_1]=d_1, [d_1,b_1]=b_1^{p},[a_1,d_1]=1\rg.$$
In the following, we claim that $-k$ and $4k$ are  quadratic non-residues modulo $p$.

If  $-k$ is a quadratic residue modulo $p$, then we may assume that $-k\equiv\alpha^2(\mod p)$. Since $p\nmid k$, we have $p\nmid\alpha$. Let $K=\lg a_1, c_1b_1^{\alpha}\rg$. Obvioulsy,
$K$ is minimal non-abelian. Note that $[d_1^p,a_1]=[d_1^p,c_1b_1^{\alpha}]=1$. We have $d_1^p\in C_G(K)=Z(K)=\lg (c_1b_1^{\alpha})^p\rg$, a contradiction.

If $4k$ is a quadratic residue modulo $p$, then we may assume that $4k\equiv\beta^2(\mod p)$. Note that $p\nmid k$. We have $p\nmid\beta$.  Let $u=2^{-1}k^{-1}\beta$.
Assume that $K=\lg b_1^p, b_1c_1^{u}\rg$. Obviously, $K$ is minimal non-abelian. Note that $$[d_1a_1^{-u},b_1^p]=[d_1a_1^{-u},b_1c_1^{u}]=1.$$
 We have $d_1a_1^{-u}\in C_G(K)=Z(K)=\lg (b_1c_1^{u})^p,d_1^p\rg$, a contradiction. Thus we get the group in the theorem.
\qed


\subsection{Extension of the group ${\mathcal M}_n(c)$}


Firstly, we consider the extension of the group ${\mathcal M}_2(3)$.

\begin{lemma}\label{5.6}
Let $G\in\mathfrak{U}$, $p\ge 5$ and $M\cong {\mathcal M}_2(3)$ is a maximal subgroup of $G$, then $G$ is one of the following groups:
\begin{itemize*}
\item[{\rm($1^{\circ}$)}]${\mathcal M}_2(4)=\lg a_1,a_2,a_3,a_4,b\mid a_1^{p^2}=a_2^p=a_3^p=a_4^p=b^{p^2}=1,[a_1,b]=b^p, [a_2,b]=a_3,[a_3,b]=a_4,[a_4,b]=a_1^p,[a_i,a_j]=1\rg, \ \mbox{where}\  1\le i<j\le 4$.

\item[{\rm(E1)}] $\lg a,b,c,d\mid
a^p=b^{p^2}=c^{p^2}=d^{p^2}=1,
[b,c]=d, [a,b]=c^{-p}, [a,c]=b^{kp}, [d,b]=b^{p}c^{-vp}, [d,c]=c^{-p}b^{tp}\rg$, where $-k$ and $(t-kv)^2+4k$ are  quadratic non-residues modulo $p$.
\end{itemize*}
\end{lemma}
\demo
Assume that $M=\lg a_1,a_2,a_3,b\mid a_1^{p^2}=a_2^p=a_3^p=b^{p^2}=1,[a_1,b]=b^p, [a_2,b]=a_3,[a_3,b]=a_1^p,[a_1,a_2]=[a_1,a_3]=[a_2,a_3]=1\rg.$
Since $A=\lg a_1,a_2,a_3,b^p\rg$ is the unique abelian maximal subgroup of $M$, $A$ is a characteristic subgroup of $M$. Thus $A\unlhd G$.
Noting that $G/A$ is of order $p^2$, we get $G'\leq A$. Hence $G$ is metabelian.
Take $x\in G\setminus M$. Then $G=\lg x,a_1,a_2,a_3,b\rg$.

Notice that $\lg a_1^p\rg=\mho_1(A)$, $\lg a_1^{p},b^p\rg=\mho_1(M)$, $\lg a_1^{p},b^p,a_3\rg=M'$ and $\lg a_1^{p},b^p,a_2,a_3\rg=\Omega_1(A)$ are characteristic subgroups of $M$.
$$1<\lg a_1^p\rg<\lg a_1^{p}, b^p\rg<\lg a_1^{p}, b^p,a_3\rg<\lg a_1^{p},b^p,a_2,a_3\rg<A<M<G$$ is a normal series of $G$.
Hence
$$[a_1,x]\in \lg a_1^p,b^p,a_2,a_3\rg,
[a_2,x]\in \lg a_1^{p}, b^p,a_3\rg,
[a_3,x]\in \lg a_1^{p}, b^p\rg,
[b^{p},x]\in \lg a_1^p\rg,
\ \mbox{and}\ a_1^p\in Z(G).$$
Replacing $x$ with suitable $xb^i$, we may assume that
\begin{equation}\label{3.27}
[a_2,x]\in\lg a_1^p,b^p\rg.
\end{equation}
By Lemma \ref{Hall-Witt}, we have $1=[b,x,a_2][x,a_2,b][a_2,b,x]=[a_3,x].$

\medskip

{\bf Case 1.} $[b^p,x]=1$

\medskip

We claim that $[a_2,x]=1.$ Otherwise, letting $K=\lg a_2,x\rg$, then $K$ is minimal non-abelian. So $C_G(K)=Z(K)=\lg x^p,[a_2,x]\rg$, which contradicts $\lg a_1^{p},b^p,a_3\rg \le C_G(K)$.

We also claim that $[a_1,x]=1.$ Otherwise, letting $K=\lg a_1,x\rg$, we have $C_G(K)=Z(K)=\lg x^p,a_1^p,[a_1,x]\rg$, which contradicts $\lg a_1^{p},b^p,a_2,a_3\rg\le C_G(K)$.

Now we prove that $G$ has an abelian maximal subgroup $\lg A,x\rg$. By Lemma \ref{p and u}, $G$ is also a $\mathcal{P}$-group. By Lemma \ref{p5.2}(2), $G$ is the group ($1^{\circ}$) in the theorem.

\medskip

{\bf Case 2.} $[b^p,x]\neq 1$.

\medskip

By calculation, $[b^p,x]=[b,x]^p\in\lg a_1^p\rg$. Without loss of generality, we may assume that
\begin{equation}\label{3.31}
[b^p,x]=a_1^p.
\end{equation}
Since $[a_1,x^p]=1$, $[b,x^p]=[b,x]^p=a_1^p$ and $[x^p,x]=1$,
we have $x^p\equiv a_3^{-1}\ (\mod \lg a_1^p\rg).$ Replacing $x$ with suitable $a_1^rx$, we may assume that $x^p=a_3^{-1}$.
By (\ref{3.27}), we may assume that $[a_2,x]=a_1^{jp}b^{kp}$. Replacing $a_2$ with $a_2b^{-jp}$, we have $[a_2,x]=b^{kp}$.
Since $a_2\not\in\lg b^p,x\rg$, $[a_2,x]\neq 1$. Hence
\begin{equation}\label{3.34}
(k,p)=1.
\end{equation}
Since  $[x,b,a_1]=1$, by Lemma \ref{Hall-Witt}, we have
$[a_1,x,b]=[b,a_1,x]^{-1}=[b^p,x]=a_1^p$.
Hence $$[a_1,x]\equiv a_3\ (\mod \lg a_1^p,b^p\rg).$$
By (\ref{3.31}), $[b,x]\equiv a_1\ (\mod \lg a_1^p,b^p,a_2,a_3\rg).$
Let $[b,x]=d$. Then
$$d^p=a_1^p, [d,x]\equiv a_3\ (\mod \lg a_1^p,b^p\rg)\ \mbox{and} \ [d,b]\equiv b^p\ (\mod \lg a_3,a_1^p\rg).
$$
 Assume that $[d,x]=a_3a_1^{sp}b^{tp}$. Replacing $b$ and $d$ with $ba_2^{-k^{-1}s}$ and $db^{-sp}$ respectively, we have $$[b,x]=d,[d,x]=a_3b^{tp},[d,b]\equiv b^p\ (\mod \lg a_3,a_1^p\rg).$$
Assume that $[d,b]=b^pa_1^{up}a_3^{v}$. Replacing $x$ and $d$ with $xa_2^{u}$ and $da_3^{-u}$ respectively, we have
$$[b,x]=d,[d,x]=a_3b^{tp},[d,b]=b^{p}a_3^v.$$
Now $G=\lg b,x,a_2\rg$ having the following definition relations:
$$b^{p^2}=x^{p^2}=d^{p^2}=a_2^p=1,$$
$$[b,x]=d, [a_2,b]=x^{-p}, [a_2,d]=1,[a_2,x]=b^{kp}, [d,b]=b^{p}x^{-vp}, [d,x]=x^{-p}b^{tp}.$$

Next, we claim that $-k$ and $(t-kv)^2+4k$ are  quadratic non-residues modulo $p$.

If  $-k$ is a quadratic residue modulo $p$, then we may assume that $-k\equiv\alpha^2(\mod p)$. Since $p\nmid k$, we have $p\nmid\alpha$. Let $K=\lg a_2, xb^{\alpha}\rg$. Obvioulsy,
$K$ is minimal non-abelian. Note that $[d^p,a_2]=[d^p,xb^{\alpha}]=1$. We have $d^p\in C_G(K)=Z(K)=\lg (xb^{\alpha})^p\rg$, a contradiction.

If $(t-kv)^2+4k$ is a quadratic residue modulo $p$, then we may assume that $(t-kv)^2+4k\equiv\beta^2(\mod p)$. Note that $p\nmid k$. We have $p\nmid t-kv+\beta$.  Let $u=2^{-1}k^{-1}(t-kv+\beta)$.
Assume that $K=\lg b^p, bx^{u}\rg$. Obvioulsy, $K$ is minimal non-abelian. Note that $$[da_2^{-v-u},b^p]=[da_2^{-v-u},bx^{u}]=1.$$
 We have $da_2^{-v-u}\in C_G(K)=Z(K)=\lg (bx^{u})^p,d^p\rg$, a contradiction.

%
%
%
Hence $G$ is the group (E1).\qed

\begin{lemma}\label{5.7}
Let $G\in\mathfrak{U}$. No maximal subgroup of \(G\) is isomorphic to the group ${\rm(E1)}$.
\end{lemma}
\demo Suppose the conclusion is not true. Then $|G|\ge p^8$. Let $M$ is a maximal subgroup of $G$ such that $M
\cong{\rm (E1)}$. Let $N=\lg b,c,d\rg$. Then $N$ is a maximal subgroup of $M$. By an argument similar to that in Lemma \ref{D2theorem}, we get $|G|\leq p^7$, a contradiction. \qed

\medskip
In the following, we consider the group ${\mathcal M}_n(c)$ with $(c,n)\ne(3,2)$.

%
%
%
%
%
\begin{lemma}\label{5.8}
Let $A$ be an abelian normal subgroup of a finite $p$-group $G\in\mathfrak{U}$,
and let $V=\Omega_1(A)=\{a\in A | a^p=1\}$. If $|V|\ge p^4$ and $|C_V(x)|\ge p^3$ for some
$x\in G$, then $x$ centralizes $A$.
\end{lemma}
\demo
Suppose that $[A,x]\ne1$. Set $E=V$ whenever $[V,x]\neq 1$; otherwise, set $E=A$.
Since $e \rightarrow [e,x]$ is a homomorphism on
$E$, we can take $e\in E$ with $[e,x]^p=1$. Let $H=\langle e, x \rangle$, then $H$ is minimal non-abelian. Hence,
$$C_V(x)\le C_G(H)=Z(H)=\langle e^p,x^p,[e,x]\rangle.$$
If $[V,x]\ne1$, then $e\in V$ and
$e^p=1$, $|C_V(x)|\le p^2$.
Otherwise it gives $|V|=|C_V(x)|\le p^3$. Both bounds contradict the hypotheses.
\qed

\begin{lemma}\label{D1theorem1}
 Suppose that $G\in\mathfrak{U}$, and $M={\mathcal M}_n(c)$, that is,
 $M=\lg a_{1}, a_{2}, b\mid a_{1}^{p^2}= a_{i}^{p^{q+1}}=
a_{j}^{p^q}=b^{p^n}=1, a_{1}^{p}=a_{r+1}^{p^{q}},
[a_{1},b]=b^{p^{n-1}}, [a_{k}, b]=a_{k+1}, [a_{p},
b]=\prod\limits_{t=2}^{p}a_{t}^{-\left(p\atop {t-1}\right)}, [a_{u},
a_{v}]=1\rg$, where $3\leq c=(p-1)q+r$, $1\leq
r\leq p-1$, $2\leq i\leq r+1$, $r+2\leq j\leq p$, $2\leq k\leq p-1$,
$1\leq u, v\leq p$, $n\geq2$ and $(c,n)\ne(3,2)$.
If $M$ is maximal in $G$, then $G$ has an abelian maximal subgroup.
\end{lemma}
\demo
Let $A=\langle b^p, a_1, \ldots,a_p\rangle, V=\Omega_1(A)$.
Then $$|V|\ge p^{1+\min\{c,p-1\}}\ge p^4,\qquad C_A(b)=Z(M)=\langle b^p\rangle \times \langle a_1^p\rangle.$$
Thus  $$K=C_V(b)=\langle a_1^p, b^{p^{n-1}} \rangle\ \mbox{and}\ D=[V,b]$$ are normal in $G$.
It follows that $|D|=|V|/|K|\ge p^2$. Notice that $A$ is the unique abelian maximal subgroup of $M$. We have $A$ is a
characteristic subgroup of $M$. Hence $A\unlhd G$ and $|G/A|=p^2$. Hence $G'\leq A$. So $G$ is metabelian.

We claim that $b^{p^{n-1}}\notin D$. Otherwise, there exists $v\in V$ such that $[v,b]=[a_1,b]=b^{p^{n-1}}$.  Hence $a_1v^{-1}\in Z(M)$. Noting that
$a_1^p=(a_1v^{-1})^p\in \mho_1(Z(M))=\langle b^{p^2}\rangle$, we get a contradiction.

Since $D\cap Z(G)\neq 1$ and $b^{p^{n-1}}\in K\setminus D$, we have $L=D\cap K$ has order $p$. Take $L < W\le D$ with $|W|=p^2$ and $W\unlhd G$. Obviously, $W\cap K=L$. Thus $[W,b]\neq1$.
Hence $b\notin C_G(W)$. Let $P=C_G(W)$. Since $W\unlhd G$ and $W\cong C_p^2$, we have $G/P\lesssim {\rm Aut}(W)$. It follows that $|G:P|=p$ and hence $P$ is a maximal subgroup of $G$.

Next, take $x\in P$. If $c=3$, then $q=0$, $r=3$ and $n\ge3$. Now, $V=\langle a_1^p,a_2,a_3,b^{p^{n-1}}\rangle$ has order $p^4$ and
$W=D=\langle a_1^p,a_3\rangle$. Noting that $\mho_{n-2}(Z(M))=\lg b^{p^{n-1}}\rg$ is normal in $G$ of order $p$, we have $b^{p^{n-1}}\in Z(G)$.
Thus $W\times\langle b^{p^{n-1}}\rangle\le C_V(x)$. Hence $|C_V(x)|\ge p^3$.
If $c\ge4$, then $|D|\ge p^3$.
Take $W < U\le D$ with $|U|=p^3$ and $U\unlhd G$. Since $U/W$ is a chief factor of $G$, we have $[U,b]\le W$. So for any $u\in U$, we have $[u,b,x]=1$.
Since $G$ is metabelian, by Lemma 3.9, we have
$[u,x,b][x,b,u][b,u,x]=1$. Noting that $[x,b,u]=1$. We have $[u,x,b]=1$. Hence $[U,x]\le U\cap K=L$.
Also $[K,x]\le L$, since $G$ acts trivially on $K/L$ of order $p$.
Since $|UK|=p^4$ and $[UK,x]\le L$, we obtain
 $$|C_V(x)|\ge |C_{UK}(x)|=\frac{|UK|}{|[UK,x]|}\ge p^3.$$
Hence, by Lemma \ref{5.8}, we have $P\le C_G(A)$. Noting that $A\le P$ and $|P/A|=p$, we conclude that $P$ is abelian.\qed

\begin{theorem}\label{zuihou}
Let $G$ be a $\mathfrak{U}$-group. If $G$ contains a proper subgroup which is isomorphic to the group ${\rm(B2)}$, then $G$ is one of the groups ${\rm(D1)}$, ${\rm(D2)}$ and ${\rm(E1)}$.
\end{theorem}
\demo We use induction on $|G|$. Let $N$ be the proper subgroup which is isomorphic
to the group (B2), and $M$ a maximal subgroup which contains $N$. If $M=N$, then,
by Lemma \ref{5.6}, $G$ is the group ${\rm(D1)}$ with $c=4$, $n=2$ or (D2), hence we
assume  from now on that $N<M$.
By induction, $M$ is one of the groups listed in the theorem. By Lemma \ref{5.7}, $M$ is not the group (E1). Hence $M$ is the group (D1) or (D2). If $M$ is the group (D2), by Lemma \ref{D2}, $G$ is the group
(E1) with $v=t=0$. If $M$ is the group (D1), by Lemmas \ref{p and u}, \ref{p5.2}, \ref{5.6}, and \ref{D1theorem1}, $G$ is the group
(E1) or (D1) with a greater $c$.
Thus the conclusion holds.\qed

\begin{rem}
If $G$ is one of the groups {\rm(C1)}, {\rm(C2)}, {\rm(D1), (\rm(D2)} and {\rm(E1)}, then $G$ is a $\mathfrak{U}$-group.${\rm(}$The details are omitted.${\rm)}$
\end{rem}

%
%
%
%

\end {document}